\documentclass[pdflatex,sn-mathphys,Numbered]{sn-jnl}

\usepackage{amsmath,amssymb,amsfonts}
\usepackage{amsthm}
\usepackage{manyfoot}
\usepackage{bm}
\usepackage{placeins}
\usepackage{xcolor}
\usepackage{tikz}
\usetikzlibrary{arrows.meta,calc,positioning}
\usepackage{enumitem}
\usepackage{booktabs}
\makeatletter
\@ifpackageloaded{natbib}{}{\usepackage[numbers,sort&compress]{natbib}\bibliographystyle{sn-mathphys-num}}
\makeatother

\colorlet{polarblue}{blue!55!black}
\colorlet{polarfill}{blue!7}
\colorlet{worstred}{red!70!black}
\tikzset{
  vec/.style={-{Stealth[length=2.4mm,width=1.9mm]},line width=0.9pt},
  cvec/.style={vec,worstred},
  polarline/.style={polarblue,line width=1.1pt},
  axis/.style={-{Stealth[length=1.8mm,width=1.4mm]},gray!70,thin},
  circ/.style={gray!55,thin},
  farcirc/.style={gray!60,densely dashed,thin},
  floorline/.style={worstred,densely dashed,thin},
  hidden/.style={densely dashed},
  pt/.style={circle,fill=black,inner sep=1.1pt},
  farpt/.style={circle,fill=worstred,inner sep=1.4pt},
  sidelab/.style={polarblue,font=\scriptsize,inner sep=1.5pt},
  lab/.style={font=\small,inner sep=1.5pt},
  panel/.style={font=\small},
  meas/.style={{Bar[width=1.6mm]}-{Bar[width=1.6mm]},thin,gray!80},
}

\theoremstyle{thmstyleone}
\newtheorem{theorem}{Theorem}[section]
\newtheorem{lemma}[theorem]{Lemma}

\newtheorem{conjecture}[theorem]{Conjecture}
\theoremstyle{thmstyletwo}
\newtheorem{example}[theorem]{Example}

\theoremstyle{thmstylethree}
\newtheorem{definition}[theorem]{Definition}

\newcommand{\R}{\mathbb{R}}
\newcommand{\cm}{\operatorname{cm}}
\newcommand{\pspan}{\operatorname{pspan}}
\newcommand{\spn}{\operatorname{span}}
\newcommand{\norm}[1]{\lVert #1\rVert}
\newcommand{\T}{^{\top}}
\newcommand{\zero}{\mathbf{0}}
\newcommand{\bbm}{\begin{bmatrix}}
\newcommand{\ebm}{\end{bmatrix}}
\newcommand{\one}{\mathbf{1}}
\begin{document}

\title[Positive bases of size $2n-1$ with maximal cosine measure]{Positive bases of size $2n-1$ with maximal cosine measure}

\author*[1]{\fnm{Gabriel} \sur{Jarry-Bolduc}}\email{gabjarry@alumni.ubc.ca}

\affil*[1]{\orgdiv{Department of Mathematics and Statistics}, \orgname{American University of Sharjah}, \orgaddress{\city{Sharjah}, \country{United Arab Emirates}}}

\abstract{\unboldmath{Direct-search methods poll the objective along a set of directions. This set is usually a positive basis. A positive basis is a set that positively spans the space and has no redundant element. The cosine measure of the set provides worst-case guarantees for these methods. It is the cosine of the largest angle between a direction of the space and its nearest element of the set. A positive basis of $\R^n$ has between $n+1$ and $2n$ elements inclusively. The maximal cosine measure is known for the sizes $n+1$, $n+2$ and $2n$. In this paper, we determine the maximal cosine measure of a positive basis of size $2n-1$. It equals $1/\sqrt{n+2}$. Up to isometry, the only optimal configuration consists of three directions at equal angles in a plane and $n-2$ pairs of opposite directions, orthogonal to the plane and to each other. The proof combines a structure theorem for these positive bases with elementary geometry. For $n=3$, the result recovers the fact that the triangular bipyramid is the best positive basis of five vectors.}}



\maketitle

\section{Introduction}

Direct-search methods minimize a function without using its true derivatives. They sample the function  using a set of directions \cite{AudetHare17}. Two properties of this set  can affect the convergence of a direct-search method. The first is that it \emph{positively spans} the space. This  means that every direction is a nonnegative combination of its elements. In this case,  at least one direction of the set points downhill whenever the gradient exists and is nonzero. A positive spanning set with no redundant element is called a \emph{positive basis}. In $\R^n$, it has at least $n+1$ elements and at most $2n$ \cite{Davis54}.

The second property is how far the steepest descent direction can be from the nearest direction of the set. This is measured by the \emph{cosine measure} of the set. It represents the cosine of the largest angle between a direction of the space and its nearest element of the set. The worst-case guarantees of direct search depend on it \cite{KLT03,DVZ16}. It is now known how to compute it exactly in finite time \cite{HJ20}, and it can be extended to sets that lie in a subspace \cite{AHJ25}. Using a \emph{complete polling strategy}, each direction costs a function evaluation at each iteration. Thus it is usually preferred to use a set with few directions, but with a large cosine measure value. These two goals compete against each other.

We call a positive basis \emph{optimal} if it has the largest cosine measure among those of its size. For the two extreme sizes, the optimal positive bases are known. At size $n+1$, it is the \emph{regular simplex}. At size $2n$, it is the set of coordinate directions and their opposites (up to isometry) \cite[Theorems~1 and~2]{Naevdal19}. For the sizes between, the authors of \cite{HJP23} studied \emph{orthogonally structured positive bases}. Orthogonally structured positive bases are the  unions of minimal positive bases of mutually orthogonal subspaces. The authors conjectured that an optimal positive basis is obtained by splitting the space into subspaces of dimensions as equal as possible and placing a regular simplex in each (Conjecture~\ref{conj:main}).

The same question can be asked on the sphere. The directions of a positive basis can be thought of as points of the unit sphere. Take equal caps centred at these points, just large enough to cover the sphere. The cosine of their angular radius is the cosine measure. In dimension three with five directions, the triangular bipyramid of Figure~\ref{fig:bipyramid} was conjectured to be optimal \cite{HJP23}. It turns out that Sch\"utte had already proved that it gives the best covering of the sphere by five points \cite{Schutte55} (see \cite{BoroczkyWintsche03} for a proof in English). More generally, B\"or\"oczky and Wintsche found the best covering of the sphere by $n+2$ points in every dimension \cite{BoroczkyWintsche03}. It consists of regular simplices in two orthogonal subspaces of dimensions as equal as possible. This set is a positive basis. So their result already solves the size $n+2$. For $n\ge4$, the same authors conjectured that the construction of \cite{HJP23} gives the best covering for every number of points from $n+3$ to $2n$ \cite{BoroczkyWintsche03}.

Our main result settles the conjecture of \cite{HJP23} for the size $2n-1$. The maximal cosine measure is $1/\sqrt{n+2}$. Up to isometry, only one configuration attains it: three directions at equal angles in a plane, together with pairs of opposite directions orthogonal to the plane and to each other (Theorem~\ref{thm:main}). In dimension three, this is the triangular bipyramid. This recovers, with a short proof, the part of Sch\"utte's theorem that concerns positive bases.

The proof utilizes a structure theorem. The structure theorem \cite{CKR25,Kerleau25} says that a positive basis of size $2n-1$ consists of a triangle and of pairs of directions. Each pair may be \emph{coupled} to one direction of the triangle, and it must be the same direction for all pairs. Each direction defines a hyperplane tangent to the unit sphere. Take $n$ linearly independent directions of the set. Their hyperplanes meet at one point, which we call a \emph{corner}. If the corner lies on or beneath all the other hyperplanes, the cosine measure is at most the reciprocal of its distance to the origin. It follows that a far corner of this kind forces a small cosine measure value.

We build far corners one direction at a time. A new direction never brings the corner closer to the origin, and the Pythagorean theorem says how far it pushes it (Lemma~\ref{lem:add}). Of the two directions of a pair, one always pushes it by at least a known amount (Lemma~\ref{lem:pair}). In its plane, the triangle has three corners, one for each choice of two of its directions. From each of them, we add one direction of every other pair and reach a corner that lies on or beneath all the other hyperplanes (Lemma~\ref{lem:three}). We take a weighted average of the squared distances of these three corners to the origin. The farthest one does at least as well as the average. In this average, the triangle contributes at least $4$ and each of the $n-2$ pairs at least $1$. So the farthest corner is at squared distance at least $n+2$.  This gives the bound $1/\sqrt{n+2}$. Equality forces the set to be an optimal orthogonally structured positive basis. Lemmas~\ref{lem:add} and~\ref{lem:pair} also give N{\ae}vdal's bound for the maximal size $2n$ in a few lines (Example~\ref{ex:maximal}).

The remainder of this paper is organized as follows. Section~\ref{sec:prelim} introduces the notation and background results.  Section~\ref{sec:main} contains the proof of the main result.


\section{Preliminaries}\label{sec:prelim}

We use bold lowercase letters for vectors and bold uppercase letters for matrices. Scalars, sets and subspaces do not use bold symbols. Vectors are  taken to be column vectors, written with square brackets: $\mathbf{x}=[x_1,\dots,x_n]\T\in\R^n$. We write $\mathbf{x}\T\mathbf{y}$ for the inner product of $\mathbf{x},\mathbf{y}\in\R^n$, and $\norm{\cdot}$ for the Euclidean norm. The coordinate vectors are $\mathbf{e}_1,\dots,\mathbf{e}_n$, and $\zero$ is the zero vector. We write $\spn\{\mathbf{a}_1,\dots,\mathbf{a}_\ell\}$ for the linear span of vectors, and $L^\perp$ for the orthogonal complement of a linear subspace $L$. All sets of directions considered are finite sets of unit vectors. This loses no generality, since the cosine measure depends on the directions of the vectors, not on their lengths.

We write $\mathbf{B}=[\mathbf{b}_1\ \cdots\ \mathbf{b}_\ell] \in \R^{n \times \ell}$ for the matrix with columns $\mathbf{b}_1,\dots,\mathbf{b}_\ell$, $\spn(\mathbf{B})$ for the linear span of its columns, and $[\mathbf{B}\ \mathbf{d}]$ for the matrix $\mathbf{B}$ with one more column $\mathbf{d} \in \R^n$. We call $\mathbf{B}$ a basis of $\R^n$ if its columns form one, and we say that it is contained in a set $D$ if its columns belong to $D$. The order of the columns will play no role.

\begin{definition}[positive spanning set and positive basis]\label{def:pb}
Let $D$ be a finite set of unit vectors in $\R^n$. Its \emph{positive span} is denoted by $\pspan(D)$ and equal to
\[
\pspan(D)=\Big\{\sum_{\mathbf{d}\in D}\lambda_{\mathbf{d}}\,\mathbf{d}:\ \lambda_{\mathbf{d}}\ge0\Big\}.
\]
The set $D$ is a \emph{positive spanning set} of $\R^n$ if $\pspan(D)=\R^n$. It is \emph{positively independent} if no $\mathbf{d}\in D$ belongs to $\pspan(D\setminus\{\mathbf{d}\})$. It is a \emph{positive basis} of $\R^n$ if it is both.
\end{definition}

A positive basis of $\R^n$ has at least $n+1$ elements and at most $2n$ inclusively \cite{Davis54}. It is called \emph{minimal} if it has $n+1$ elements, like $\{\mathbf{e}_1,\dots,\mathbf{e}_n,-(\mathbf{e}_1+\dots+\mathbf{e}_n)/\sqrt n\}$, and called  \emph{maximal} if it has $2n$, like $\{\pm \mathbf{e}_1,\dots,\pm \mathbf{e}_n\}$. Note that every size in  between can occur.

\begin{definition}[cosine measure]\label{def:cm}
The \emph{cosine measure} of a nonempty finite set $D$ of unit vectors of $\R^n$ is denoted by $\cm(D)$  and  equal to
\[
\cm(D)=\min_{\substack{\mathbf{u}\in\R^n\\ \norm{\mathbf{u}}=1}}\ \max_{\mathbf{d}\in D}\ \mathbf{u}\T\mathbf{d} .
\]
\end{definition}

In words, $\cm(D)$ is the cosine of the largest angle between a direction $\mathbf{u}$ of the space and its nearest vector of $D$.

A \emph{regular simplex} of $\R^n$ is a set of $n+1$ unit vectors at equal angles. Its cosine measure is known to be $1/n$ (see \cite{JNS20} for a way to construct such a set and to align it with a given direction). It is  the largest possible value at size $n+1$ \cite[Theorem~1]{Naevdal19}. In the same way, a regular simplex of a plane $L$ is a set of three unit vectors of $L$ at mutual angles of $120^\circ$. Their inner products are $-\frac12$.

Our proof is built on the following fact. Each $\mathbf{d}\in D$ defines the half-space $\{\mathbf{x}:\mathbf{x}\T\mathbf{d}\le1\}$. Its boundary is the hyperplane tangent to the unit sphere at $\mathbf{d}$. We say that a point $\mathbf{x}$ is \emph{admissible} for $D$ if it lies in all these half-spaces, that is, if $\mathbf{x}\T\mathbf{d}\le1$ for every $\mathbf{d}\in D$. The admissible points form a polyhedron wrapped around the unit ball, with one facet per direction. This point of view is taken from \cite{HareSun25}. In this language, an admissible point far from the origin forces a small cosine measure.

\begin{lemma}[a far admissible point]\label{lem:far}
Let $D$ be a nonempty finite set of unit vectors in $\R^n$, and let $\mathbf{x}\ne\zero$ be admissible for $D$. Then $\cm(D)\le1/\norm{\mathbf{x}}$.
\end{lemma}

\begin{proof}
The unit vector $\mathbf{u}=\mathbf{x}/\norm{\mathbf{x}}$ satisfies $\mathbf{u}\T\mathbf{d}\le1/\norm{\mathbf{x}}$ for every $\mathbf{d}\in D$, and $\cm(D)$ is the smallest value of $\max_{\mathbf{d}\in D}\mathbf{u}\T\mathbf{d}$ over all unit vectors $\mathbf{u}$.
\end{proof}

A natural place to look for far admissible points is where the tangent hyperplanes of several vectors of $D$ meet.

\begin{definition}[corner]\label{def:corner}
Let the columns of $\mathbf{B}$ be linearly independent unit vectors of $\R^n$. The \emph{corner} of $\mathbf{B}$ is the point $\mathbf{x}_{\mathbf{B}}$ of $\spn(\mathbf{B})$ such that $\mathbf{x}_{\mathbf{B}}\T\mathbf{b}=1$ for every column $\mathbf{b}$ of $\mathbf{B}$.
\end{definition}

The corner exists and is unique. Indeed, a point $\mathbf{x}=\mathbf{B}\mathbf{y}$ of $\spn(\mathbf{B})$ satisfies the conditions exactly when $\mathbf{B}\T\mathbf{B}\mathbf{y}=\one$, where $\one$ is the vector of ones. The matrix $\mathbf{B}\T\mathbf{B}$ is invertible, because the columns of $\mathbf{B}$ are linearly independent. So $\mathbf{x}_{\mathbf{B}}=\mathbf{B}(\mathbf{B}\T\mathbf{B})^{-1}\one$. Its norm is at least $1$, because $1=\mathbf{x}_{\mathbf{B}}\T\mathbf{b}\le\norm{\mathbf{x}_{\mathbf{B}}}$ for any column $\mathbf{b}$ of $\mathbf{B}$. Equality requires $\mathbf{x}_{\mathbf{B}}=\mathbf{b}$, so the norm is greater than $1$ when $\mathbf{B}$ has at least two columns.

Two cases come up often. The corner of a single unit vector $\mathbf{b}$ is $\mathbf{b}$ itself. The corner $\mathbf{x}$ of two linearly independent unit vectors $\mathbf{a}$ and $\mathbf{b}$ satisfies
\begin{equation}\label{eq:two}
\mathbf{x}=\frac{\mathbf{a}+\mathbf{b}}{1+\mathbf{a}\T\mathbf{b}}\qquad\text{and}\qquad\norm{\mathbf{x}}^2=\frac{2}{1+\mathbf{a}\T\mathbf{b}} .
\end{equation}
Indeed, this point lies in $\spn\{\mathbf{a},\mathbf{b}\}$, and $\mathbf{x}\T\mathbf{a}=\mathbf{x}\T\mathbf{b}=1$.

The corner of a basis $\mathbf{B}$ of $\R^n$ is the point where the $n$ tangent hyperplanes of its columns meet. If such a basis is contained in $D$ and its corner is admissible for $D$, then $\cm(D)\le1/\norm{\mathbf{x}_{\mathbf{B}}}$ by Lemma~\ref{lem:far}.

The corner of a basis is a rescaling of a known object. The unit vector $\mathbf{u}_{\mathbf{B}}=\mathbf{x}_{\mathbf{B}}/\norm{\mathbf{x}_{\mathbf{B}}}$ has the same inner product $\gamma_{\mathbf{B}}=1/\norm{\mathbf{x}_{\mathbf{B}}}$ with every column of $\mathbf{B}$. These are the vector and the value of \cite[Lemma~1]{Naevdal19}, which the algorithm of \cite{HJ20} computes for each basis.

\begin{figure}[htbp]
\centering
\begin{tikzpicture}[scale=0.929,font=\small]
  \def\ra{2.613126}
  \coordinate (O) at (0,0);
  \coordinate (A) at (1,1);
  \coordinate (B) at (1,-2.414214);
  \coordinate (C) at (-2.414214,1);
  \fill[polarfill] (A) -- (B) -- (C) -- cycle;
  \draw[axis] (-3.25,0) -- (1.95,0) node[right] {$x_1$};
  \draw[axis] (0,-2.85) -- (0,1.95) node[above] {$x_2$};
  \draw[circ] (O) circle (1);
  \draw[farcirc] (O) circle (\ra);
  \draw[polarline] (A) -- (B) -- (C) -- cycle;
  \node[sidelab,rotate=90,below] at (1,-1.45) {$x_1=1$};
  \node[sidelab,above] at (-0.75,1) {$x_2=1$};
  \node[sidelab,rotate=-45,below] at (-0.95,-0.95) {$x_1+x_2=-\sqrt2$};
  \draw[vec] (O) -- (1,0);
  \draw[vec] (O) -- (0,1);
  \draw[vec] (O) -- (-0.707107,-0.707107);
  \node[lab] at (0.66,0.24) {$\mathbf{e}_1$};
  \node[lab] at (0.27,0.66) {$\mathbf{e}_2$};
  \node[lab] at (-0.66,-0.3) {$\mathbf{w}$};
  \draw[worstred,densely dotted] (0.3826834,-0.9238795) -- (B);
  \draw[worstred,densely dotted] (-0.9238795,0.3826834) -- (C);
  \draw[cvec] (O) -- (0.3826834,-0.9238795);
  \draw[cvec] (O) -- (-0.9238795,0.3826834);
  \node[pt] at (A) {}; \node[lab,above right=-1pt] at (A) {$\mathbf{p}_3$};
  \node[farpt] at (B) {}; \node[lab,right=2pt] at (B) {$\mathbf{p}_1$};
  \node[farpt] at (C) {}; \node[lab,above left=0pt] at (C) {$\mathbf{p}_2$};
  \node[pt,inner sep=0.8pt] at (O) {};
\end{tikzpicture}
\caption{The admissible points of the set $D$ of Example~\ref{ex:polar} form a triangle. Each side is tangent to the unit circle at a vector of $D$. Each vertex is the corner of a basis contained in $D$. The farthest corners $\mathbf{p}_1,\mathbf{p}_2$ (in red) lie on the dashed circle of radius $\sqrt{4+2\sqrt2}$. The red arrows point at them. They are the directions farthest from the vectors of $D$.}
\label{fig:polar2d}
\end{figure}
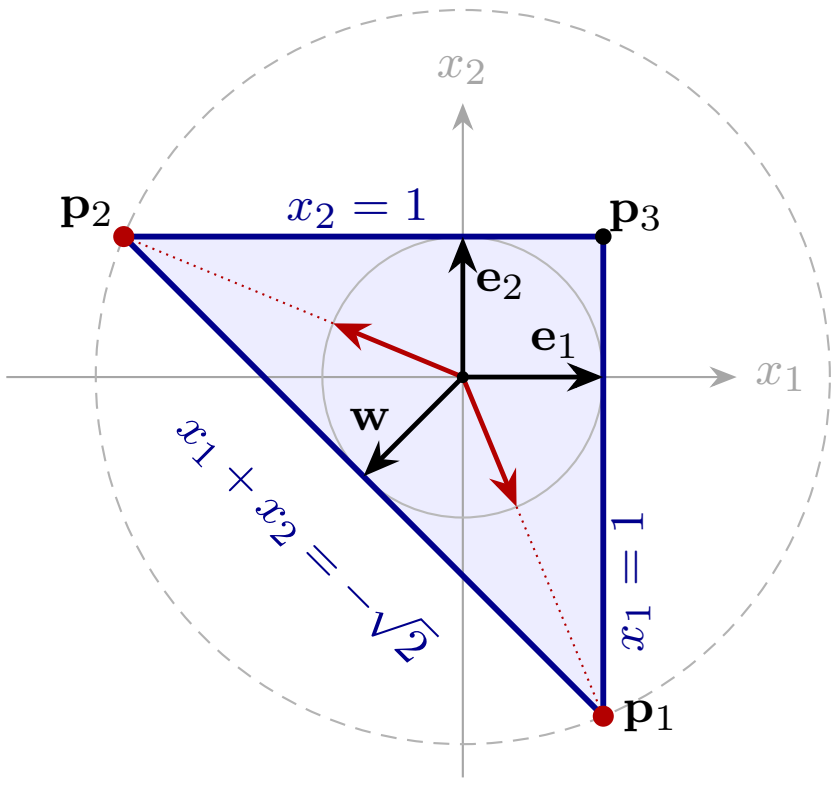

\begin{example}\label{ex:polar}
Let $D=\{\mathbf{e}_1,\mathbf{e}_2,\mathbf{w}\}\subset\R^2$ with $\mathbf{w}=-(\mathbf{e}_1+\mathbf{e}_2)/\sqrt2$. Its admissible points form the triangle of Figure~\ref{fig:polar2d}, cut out by $x_1\le1$, $x_2\le1$ and $x_1+x_2\ge-\sqrt2$. The set $D$ contains three bases of $\R^2$, and their corners are the vertices of the triangle: $\mathbf{p}_3=[1,1]\T$ for $[\mathbf{e}_1\ \mathbf{e}_2]$, $\mathbf{p}_1=[1,\,-1-\sqrt2]\T$ for $[\mathbf{e}_1\ \mathbf{w}]$, and $\mathbf{p}_2=[-1-\sqrt2,\,1]\T$ for $[\mathbf{e}_2\ \mathbf{w}]$. All three are admissible. The farthest ones are $\mathbf{p}_1$ and $\mathbf{p}_2$, at distance $\sqrt{4+2\sqrt2}$. So $\cm(D)\le1/\sqrt{4+2\sqrt2}=\cos(67.5^\circ)\approx0.383$ by Lemma~\ref{lem:far}. 
\end{example}

We can now state the question of \cite{HJP23} precisely. Place regular simplices in mutually orthogonal subspaces of dimensions $m_1,\dots,m_k$, with sum $n$. They form a positive basis of size $n+k$, and its cosine measure is $(m_1^2+\dots+m_k^2)^{-1/2}$ \cite[Theorem~3.2]{HJKR24}. This value is largest when the $m_i$ differ by at most one. Such a set is called an optimal orthogonally structured positive basis in \cite{HJP23}.

\begin{conjecture}[{\cite{HJP23}}]\label{conj:main}
Let $n+1<s<2n$ and $k=s-n$. Let $m_1,\dots,m_k$ be positive integers of sum $n$ that differ by at most one. Then every positive basis $D$ of $\R^n$ consisting of $s$ unit vectors satisfies
\[
\cm(D)\ \le\ \frac{1}{\sqrt{m_1^2+\dots+m_k^2}} ,
\]
with equality for regular simplices in mutually orthogonal subspaces of dimensions $m_1,\dots,m_k$.
\end{conjecture}

It is known that the bound holds at the extreme sizes $s=n+1$ and $s=2n$ \cite[Theorems~1 and~2]{Naevdal19}. Moreover, the size $s=n+2$ was solved by B\"or\"oczky and Wintsche \cite{BoroczkyWintsche03}. We now prove the bound for the size $s=2n-1$.

\section{Main results}\label{sec:main}

By Lemma~\ref{lem:far}, one far admissible point is enough to bound the cosine measure from above. We look for it among the corners. The approach is the following. We build a basis of $\R^n$ contained in $D$ one vector at a time. At each step, the vectors chosen so far have a corner, and we track its distance to the origin. At the end, we check that the corner reached is admissible. We begin by  measuring the effect of adding one vector to a linearly independent set.

\vspace{0.2cm}
\begin{lemma}[adding a vector]\label{lem:add}
Let the columns of $\mathbf{B}$ be linearly independent unit vectors of $\R^n$. Let $\mathbf{d}$ be a unit vector outside $\spn(\mathbf{B})$, at distance $\delta>0$ from $\spn(\mathbf{B})$. Then the corner moves orthogonally to $\spn(\mathbf{B})$, i.e., $\mathbf{x}_{[\mathbf{B}\ \mathbf{d}]}-\mathbf{x}_{\mathbf{B}}$ is orthogonal to $\spn(\mathbf{B})$.  Moreover,
\begin{equation}\label{eq:add}
\norm{\mathbf{x}_{[\mathbf{B}\ \mathbf{d}]}}^2=\norm{\mathbf{x}_{\mathbf{B}}}^2+\Big(\frac{1-\mathbf{d}\T\mathbf{x}_{\mathbf{B}}}{\delta}\Big)^2.
\end{equation}
\end{lemma}

\begin{proof}
Write $\mathbf{d}=\mathbf{z}+\mathbf{q}$, with $\mathbf{z}\in\spn(\mathbf{B})$ and $\mathbf{q}$ orthogonal to $\spn(\mathbf{B})$. Then $\norm{\mathbf{q}}=\delta$ and $\mathbf{q}\T\mathbf{d}=\norm{\mathbf{q}}^2=\delta^2$. Consider the point
\[
\mathbf{x}=\mathbf{x}_{\mathbf{B}}+t\,\mathbf{q},\qquad\text{where}\quad t=\frac{1-\mathbf{d}\T\mathbf{x}_{\mathbf{B}}}{\delta^2}.
\]
It lies in $\spn([\mathbf{B}\ \mathbf{d}])$. For every column $\mathbf{b}$ of $\mathbf{B}$, we have $\mathbf{x}\T\mathbf{b}=\mathbf{x}_{\mathbf{B}}\T\mathbf{b}=1$, because $\mathbf{q}$ is orthogonal to $\mathbf{b}$. Also $\mathbf{x}\T\mathbf{d}=\mathbf{d}\T\mathbf{x}_{\mathbf{B}}+t\,\mathbf{q}\T\mathbf{d}=\mathbf{d}\T\mathbf{x}_{\mathbf{B}}+t\,\delta^2$. By the choice of $t$, this equals $\mathbf{d}\T\mathbf{x}_{\mathbf{B}}+(1-\mathbf{d}\T\mathbf{x}_{\mathbf{B}})=1$. So $\mathbf{x}$ is the corner of $[\mathbf{B}\ \mathbf{d}]$, and it differs from $\mathbf{x}_{\mathbf{B}}$ by a multiple of $\mathbf{q}$. Since $\mathbf{q}$ is orthogonal to $\mathbf{x}_{\mathbf{B}}$, the Pythagorean theorem gives $\norm{\mathbf{x}}^2=\norm{\mathbf{x}_{\mathbf{B}}}^2+t^2\delta^2$.
\end{proof}

\begin{figure}[htbp]
\centering
\begin{tikzpicture}[scale=1.5,font=\small]
  \coordinate (O) at (0,0);
  \coordinate (Bv) at (1,0);                 
  \coordinate (Dv) at (-0.4226,0.9063);      
  \coordinate (F) at (0.3988,1.2893);        
  \coordinate (N) at (1,1.5697);             
  \draw[gray!70,thin] (-1.75,0) -- (2.15,0);
  \node[lab,gray!70!black,anchor=west] at (2.17,0) {$\spn(\mathbf{B})$};
  \draw[circ] (O) circle (1);
  \draw[polarblue,thin] (1,-0.4) -- (1,2.0);
  \draw[polarline] (-1.3289,0.4837) -- (1.5713,1.8360);
  \node[lab,polarblue,anchor=east] at (-1.36,0.47) {$\mathbf{x}\T\mathbf{d}=1$};
  \draw[densely dashed,gray!60!black] (Bv) -- (F);
  \draw[gray!60!black,thin] (0.4411,1.1987) -- (0.5317,1.2409) -- (0.4894,1.3316);
  \node[lab,gray!40!black] at (0.22,0.60) {gap of $\mathbf{d}$};
  \draw[densely dashed,gray!60!black] (Dv) -- (-0.4226,0);
  \draw[gray!60!black,thin] (-0.4226,0.1) -- (-0.3226,0.1) -- (-0.3226,0);
  \node[lab,gray!40!black,anchor=east] at (-0.45,0.42) {$\delta$};
  \draw[vec] (O) -- (Bv);
  \draw[vec] (O) -- (Dv);
  \node[lab] at (0.5,-0.17) {$\mathbf{b}$};
  \node[lab,anchor=south east] at (-0.42,0.93) {$\mathbf{d}$};
  \draw[gray!60!black,thin] (1,0.1) -- (0.9,0.1) -- (0.9,0);
  \draw[cvec] (Bv) -- (N);
  \node[lab,worstred,anchor=west] at (1.05,0.78) {$|1-\mathbf{d}\T\mathbf{x}_{\mathbf{B}}|/\delta$};
  \node[pt] at (Bv) {};
  \node[lab,anchor=north west] at (1.03,-0.04) {$\mathbf{x}_{\mathbf{B}}=\mathbf{b}$};
  \node[farpt] at (N) {};
  \node[lab,anchor=west] at (1.17,1.40) {$\mathbf{x}_{[\mathbf{B}\ \mathbf{d}]}$};
  \node[pt,inner sep=0.8pt] at (O) {};
\end{tikzpicture}
\caption{Lemma~\ref{lem:add} in the plane, with $\mathbf{B}=[\mathbf{b}]$. The old corner is $\mathbf{x}_{\mathbf{B}}=\mathbf{b}$. The gap of $\mathbf{d}$ is the distance from the old corner to the tangent line of $\mathbf{d}$ (dashed). The corner moves orthogonally to $\spn(\mathbf{B})$ until it reaches this line (red arrow).} 
\label{fig:add}
\end{figure}
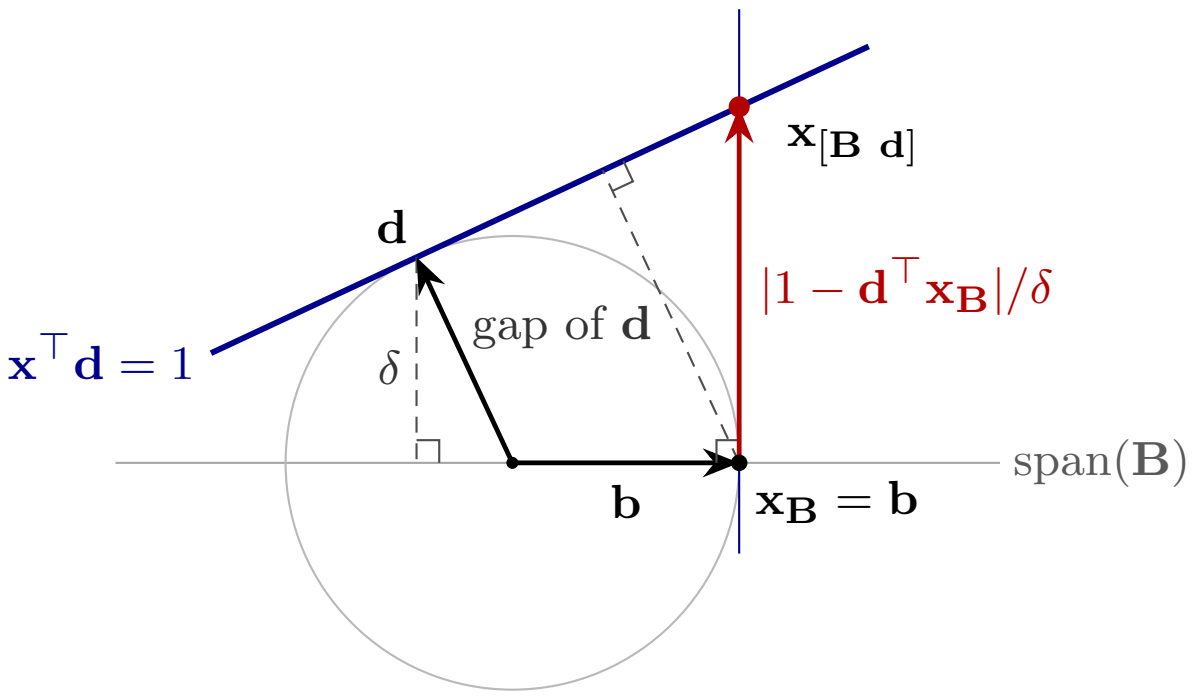

Figure~\ref{fig:add} illustrates Lemma~\ref{lem:add} in the plane. For any $\mathbf{p}\in\R^n$, we call $1-\mathbf{p}\T\mathbf{x}_{\mathbf{B}}$ the \emph{gap} of $\mathbf{p}$ at the corner $\mathbf{x}_{\mathbf{B}}$. We will use it for vectors of $D$ and for points of the segment between two of them. Consider the gap of the new vector $\mathbf{d}$. In absolute value, it is the distance from the old corner $\mathbf{x}_{\mathbf{B}}$ to the hyperplane $\{\mathbf{x}:\mathbf{x}\T\mathbf{d}=1\}$, which is tangent to the unit sphere at $\mathbf{d}$. Note that it can be negative: this happens when $\mathbf{d}\T\mathbf{x}_{\mathbf{B}}>1$ (which is possible because $\norm{\mathbf{x}_{\mathbf{B}}}$ can be greater than $1$). The new corner $\mathbf{x}_{[\mathbf{B}\ \mathbf{d}]}$ lies on this hyperplane. To reach it, the corner moves orthogonally to $\spn(\mathbf{B})$ by a distance of  $|1-\mathbf{d}\T\mathbf{x}_{\mathbf{B}}|/\delta$. By \eqref{eq:add}, the square of this distance is added to the squared norm of the corner. For example, if $\mathbf{d}$ is orthogonal to $\spn(\mathbf{B})$, then $\mathbf{d}\T\mathbf{x}_{\mathbf{B}}=0$ and $\delta=1$. In this case, the gap of $\mathbf{d}$ is $1$, and $\mathbf{d}$ adds exactly $1$ to the squared norm of the corner.

\FloatBarrier

In a positive basis of size $2n-1$, all the vectors but one come in pairs. To add a pair to the basis under construction, we must choose one of its two vectors. We choose the \emph{better} one, i.e., the one that pushes the corner farther. Let $\mathbf{v}$ and $\mathbf{w}$ be the two vectors, and suppose that some point $\mathbf{c}$ of the segment between them already lies in $\spn(\mathbf{B})$. This will be the case each time we add a pair (Example~\ref{ex:maximal} and Lemma~\ref{lem:three}). The gap of $\mathbf{c}$ is a weighted average of the gaps of $\mathbf{v}$ and $\mathbf{w}$. In absolute value, an average cannot exceed both of its terms. So one of the two vectors has a gap at least as large in absolute value. Hence, it moves the corner at least that far.
\vspace{0.2cm}
\begin{lemma}[a pair]\label{lem:pair}
Let the columns of $\mathbf{B}$ be linearly independent unit vectors of $\R^n$. Let $\mathbf{v}$ and $\mathbf{w}$ be unit vectors, and let $\mathbf{c}$ be a point of the segment from $\mathbf{v}$ to $\mathbf{w}$, other than its endpoints. Suppose that $\mathbf{c}$ lies in $\spn(\mathbf{B})$ and that $\mathbf{v}$ does not. Then $\mathbf{w}$ does not either, and
\begin{equation}\label{eq:pair}
\max_{\mathbf{d}\in\{\mathbf{v},\mathbf{w}\}}\norm{\mathbf{x}_{[\mathbf{B}\ \mathbf{d}]}}^2\ \ge\ \norm{\mathbf{x}_{\mathbf{B}}}^2+(1-\mathbf{c}\T\mathbf{x}_{\mathbf{B}})^2 .
\end{equation}
Moreover, if $\mathbf{c}\T\mathbf{x}_{\mathbf{B}}\ne1$ and equality holds in \eqref{eq:pair}, then $\mathbf{v}$ or $\mathbf{w}$ is orthogonal to $\spn(\mathbf{B})$.
\end{lemma}

\begin{proof}
If $\mathbf{w}$ was in $\spn(\mathbf{B})$, the line through $\mathbf{c}$ and $\mathbf{w}$ would be in $\spn(\mathbf{B})$, and $\mathbf{v}$ with it. So $\mathbf{w}\notin\spn(\mathbf{B})$, and Lemma~\ref{lem:add} applies to both vectors.

The point $\mathbf{c}$ is a weighted average of $\mathbf{v}$ and $\mathbf{w}$, with positive weights. So its gap $\tau=1-\mathbf{c}\T\mathbf{x}_{\mathbf{B}}$ is the same weighted average of the gaps $1-\mathbf{v}\T\mathbf{x}_{\mathbf{B}}$ and $1-\mathbf{w}\T\mathbf{x}_{\mathbf{B}}$. An average lies between its two terms. So one of the two vectors has a gap $r$ with $|r|\ge|\tau|$. By Lemma~\ref{lem:add}, adding this vector adds $(r/\delta)^2$ to the squared norm of the corner (recall $\delta$ is its distance to $\spn(\mathbf{B})$). A unit vector is at distance at most $1$ from any subspace, so $\delta\le1$. Hence this vector adds at least $r^2\ge\tau^2$. The left-hand side of \eqref{eq:pair} is at least the squared norm reached with this vector, so \eqref{eq:pair} holds.

Suppose now that $\tau\ne0$ and that equality holds in \eqref{eq:pair}. Then the vector above adds exactly $\tau^2$. So $(r/\delta)^2=r^2=\tau^2$. Since $r\ne0$, this gives $\delta=1$. A unit vector at distance $1$ from a subspace is orthogonal to it. So this vector, which is $\mathbf{v}$ or $\mathbf{w}$, is orthogonal to $\spn(\mathbf{B})$.
\end{proof}

The simplest case is a pair of opposite vectors. It recovers a known theorem.

\begin{figure}[htbp]
\centering
\begin{tikzpicture}[scale=0.929,font=\small]
\begin{scope}
  \coordinate (O) at (0,0);
  \coordinate (A) at (1,0.577350);   
  \coordinate (B) at (1,-1.732051);  
  \coordinate (C) at (-1,-0.577350); 
  \coordinate (Dd) at (-1,1.732051); 
  \fill[polarfill] (A) -- (B) -- (C) -- (Dd) -- cycle;
  \draw[axis] (-2.35,0) -- (2.35,0) node[right] {$x_1$};
  \draw[axis] (0,-2.35) -- (0,2.35) node[above] {$x_2$};
  \draw[circ] (O) circle (1);
  \draw[farcirc] (O) circle (2);
  \draw[polarline] (A) -- (B) -- (C) -- (Dd) -- cycle;
  \draw[vec] (O) -- (1,0);
  \draw[vec] (O) -- (-1,0);
  \draw[vec] (O) -- (0.5,0.866025);
  \draw[vec] (O) -- (-0.5,-0.866025);
  \node[lab] at (0.5,-0.2) {$\mathbf{v}_1$};
  \node[lab] at (-0.5,0.2) {$-\mathbf{v}_1$};
  \node[lab] at (0.52,0.3) {$\mathbf{v}_2$};
  \node[lab] at (-0.6,-0.3) {$-\mathbf{v}_2$};
  \node[pt] at (A) {};  \node[lab,right=1pt] at (A) {$\tfrac43$};
  \node[pt] at (C) {};  \node[lab,left=1pt] at (C) {$\tfrac43$};
  \node[farpt] at (B) {}; \node[lab,right=1pt] at (B) {$4$};
  \node[farpt] at (Dd) {}; \node[lab,left=1pt] at (Dd) {$4$};
  \node[pt,inner sep=0.8pt] at (O) {};
  \node[panel] at (0,-2.75) {(a) $\mathbf{v}_1\T\mathbf{v}_2=\frac12$};
\end{scope}
\begin{scope}[xshift=5.4cm]
  \coordinate (O) at (0,0);
  \fill[polarfill] (1,1) -- (1,-1) -- (-1,-1) -- (-1,1) -- cycle;
  \draw[axis] (-2.35,0) -- (2.35,0) node[right] {$x_1$};
  \draw[axis] (0,-2.35) -- (0,2.35) node[above] {$x_2$};
  \draw[circ] (O) circle (1);
  \draw[farcirc] (O) circle (1.414214);
  \draw[polarline] (1,1) -- (1,-1) -- (-1,-1) -- (-1,1) -- cycle;
  \draw[vec] (O) -- (1,0);
  \draw[vec] (O) -- (-1,0);
  \draw[vec] (O) -- (0,1);
  \draw[vec] (O) -- (0,-1);
  \node[lab] at (0.5,-0.2) {$\mathbf{v}_1$};
  \node[lab] at (-0.5,0.2) {$-\mathbf{v}_1$};
  \node[lab] at (0.22,0.5) {$\mathbf{v}_2$};
  \node[lab] at (-0.3,-0.5) {$-\mathbf{v}_2$};
  \foreach \p/\a in {{(1,1)}/above right,{(1,-1)}/below right,{(-1,-1)}/below left,{(-1,1)}/above left}
    {\node[farpt] at \p {}; \node[lab,\a=0pt] at \p {$2$};}
  \node[pt,inner sep=0.8pt] at (O) {};
  \node[panel] at (0,-2.75) {(b) $\mathbf{v}_1\T\mathbf{v}_2=0$};
\end{scope}
\end{tikzpicture}
\caption{The admissible points of the set $D$ of Example~\ref{ex:maximal} for $n=2$. The numbers are the squared norms of the corners. Begin with $\mathbf{B}=[\mathbf{v}_1]$. Its corner is the point $\mathbf{v}_1$, of squared norm $1$. (a) For $\mathbf{v}_2$ at $60^\circ$ from $\mathbf{v}_1$, the vector $\mathbf{v}_2$ adds only $\frac13$, but $-\mathbf{v}_2$ adds $3$ (it is the better one). The farthest corners (in red) are at distance $2$, so $\cm(D)\le\frac12$. (b) For an orthonormal basis, $\mathbf{v}_2$ and $-\mathbf{v}_2$ both add exactly $1$, and we get $\cm(D)\le1/\sqrt2$.}
\label{fig:maximal}
\end{figure}
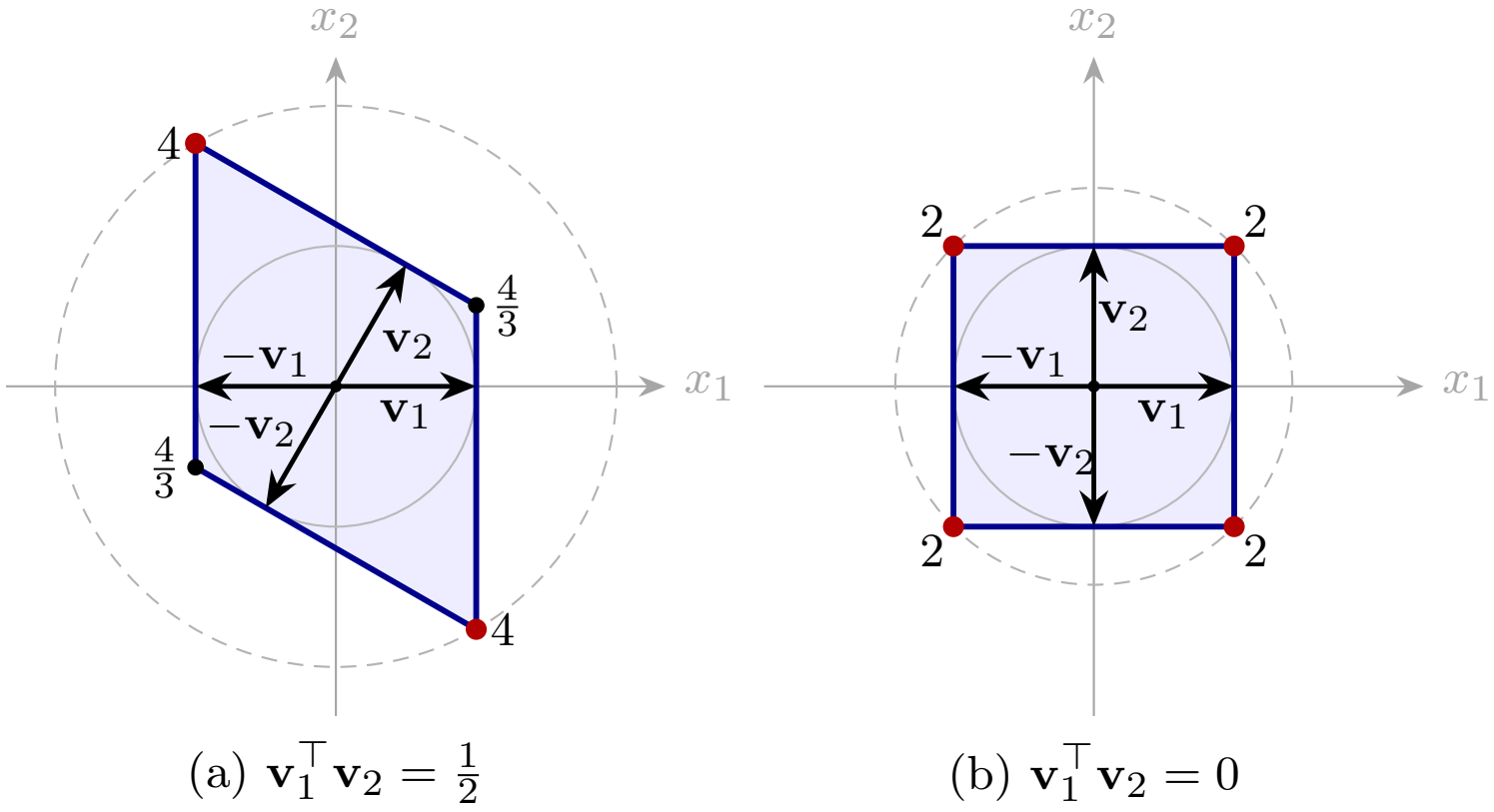

\begin{example}[the maximal size]\label{ex:maximal}
Let $D=\{\pm\mathbf{v}_1,\dots,\pm\mathbf{v}_n\}$, where $\mathbf{v}_1,\dots,\mathbf{v}_n$ is a linear basis of $\R^n$ made of unit vectors. Every positive basis of size $2n$ has this form \cite{Romanowicz87,Regis16}. Begin with $\mathbf{B}=[\mathbf{v}_1]$, whose corner has squared norm $1$. Then take $k=2,\dots,n$ one after the other. The midpoint of $\mathbf{v}_k$ and $-\mathbf{v}_k$ is $\mathbf{c}=\zero$. It lies in $\spn(\mathbf{B})$, and its gap is $1-\zero\T\mathbf{x}_{\mathbf{B}}=1$. By Lemma~\ref{lem:pair}, the better of $\mathbf{v}_k$ and $-\mathbf{v}_k$ adds at least $1$, and we add it to $\mathbf{B}$. After these $n-1$ steps, $\mathbf{B}$ is a basis of $\R^n$ contained in $D$, with $\norm{\mathbf{x}_{\mathbf{B}}}^2\ge1+(n-1)=n$. Its corner is admissible. Indeed, for every $k$, one of $\mathbf{v}_k$ and $-\mathbf{v}_k$ is a column of $\mathbf{B}$, so $\mathbf{x}_{\mathbf{B}}\T\mathbf{v}_k=\pm1$ and $\mathbf{x}_{\mathbf{B}}\T(\pm\mathbf{v}_k)\le1$. So $\cm(D)\le1/\sqrt n$ by Lemma~\ref{lem:far}. This is N{\ae}vdal's bound \cite[Theorem~2]{Naevdal19}. Suppose now that $\cm(D)=1/\sqrt n$. Then $\norm{\mathbf{x}_{\mathbf{B}}}^2\le n$, so every step adds exactly $1$. By the equality case of Lemma~\ref{lem:pair}, each $\mathbf{v}_k$ is orthogonal to $\mathbf{v}_1,\dots,\mathbf{v}_{k-1}$. Therefore, the vectors $\mathbf{v}_k$ are orthonormal. Figure~\ref{fig:maximal} shows both cases for $n=2$.
\end{example}

The structure of positive bases of size $2n-1$ is completely described in \cite[Theorem~5.3]{CKR25} and \cite{Kerleau25}. For unit vectors, the description reads as follows.
\vspace{0.2cm}
\begin{theorem}[structure theorem {\cite{CKR25,Kerleau25}}]\label{thm:structure}
Let $n\ge2$. Let $D$ be a positive basis of $\R^n$ consisting of $2n-1$ unit vectors. Then the elements of $D$ can be labelled
\[
D=\{\mathbf{s}\}\cup\{\mathbf{v}_1,\mathbf{w}_1\}\cup\dots\cup\{\mathbf{v}_{n-1},\mathbf{w}_{n-1}\}
\]
so that $\mathbf{s},\mathbf{v}_1,\dots,\mathbf{v}_{n-1}$ is a linear basis of $\R^n$ and, for every $k$, the segment from $\mathbf{v}_k$ to $\mathbf{w}_k$ contains a point $\mathbf{c}_k$ of the segment from the origin to $-\mathbf{s}$, with $\mathbf{c}_k\ne-\mathbf{s}$. Moreover, $\mathbf{c}_1\ne\zero$. Conversely, every set of this form is a positive basis of $\R^n$.
\end{theorem}

For each $k$, the vectors $\mathbf{v}_k$ and $\mathbf{w}_k$ form a \emph{pair}. The segment that joins them is a chord of the unit sphere. It crosses $\spn\{\mathbf{s}\}$, the line of $\mathbf{s}$, at the point $\mathbf{c}_k$, which we call the \emph{crossing point} of the pair. This point is at distance less than $1$ from the origin, because $\mathbf{c}_k\ne-\mathbf{s}$. So it lies strictly between $\mathbf{v}_k$ and $\mathbf{w}_k$. Since $\mathbf{c}_k$ is a multiple of $\mathbf{s}$, it follows that $\mathbf{w}_k$ is a combination of $\mathbf{s}$ and $\mathbf{v}_k$ with a nonzero coefficient on $\mathbf{v}_k$. Hence
\begin{equation}\label{eq:plane}
\spn\{\mathbf{s},\mathbf{v}_k\}=\spn\{\mathbf{s},\mathbf{w}_k\}.
\end{equation}
If $\mathbf{c}_k=\zero$, it means that the chord passes through the origin, so $\mathbf{w}_k=-\mathbf{v}_k$, and the pair is said to be \emph{uncoupled}. Otherwise, the chord passes on the side of $-\mathbf{s}$, and the pair is said to be \emph{coupled} to $\mathbf{s}$. All couplings go to the same vector $\mathbf{s}$, the \emph{shared vector} of $D$. For each coupled pair, we call $\{\mathbf{s},\mathbf{v}_k,\mathbf{w}_k\}$ a \emph{triangle} of $D$. By \eqref{eq:plane}, its three vectors lie in the plane $\spn\{\mathbf{s},\mathbf{v}_k\}$. So $D$ has one triangle for each coupled pair, and at least one by Theorem~\ref{thm:structure}. Since the pairs can be numbered in any order, we number them so that $\mathbf{c}_1$ is the crossing point farthest from the origin. From now on, the triangle means $\{\mathbf{s},\mathbf{v}_1,\mathbf{w}_1\}$, and its plane is $L=\spn\{\mathbf{s},\mathbf{v}_1\}$. With this numbering, every $\mathbf{c}_k$ lies on the segment from the origin to $\mathbf{c}_1$. Lemma~\ref{lem:three} utilizes this.

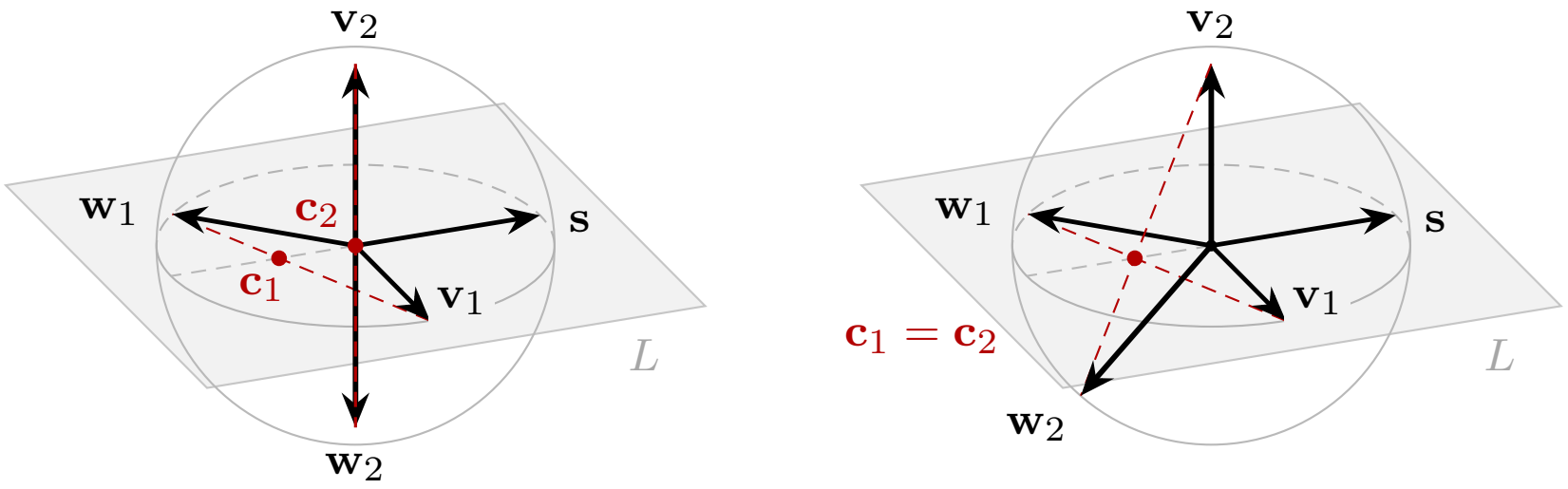
\begin{figure}[htbp]
\centering
\newcommand{\hookpanel}[2]{%
  \begin{scope}[#1]
    \coordinate (O) at (0,0);
    \coordinate (Eone) at (0.3746,-0.3771);
    \coordinate (Etwo) at (0.9272,0.1524);
    \coordinate (Wone) at (-0.9205,0.1589);
    \coordinate (Ethree) at (0,0.9135);
    \coordinate (mEthree) at (0,-0.9135);
    \fill[gray!10] (1.7574,-0.3034) -- (-0.7460,-0.7148) -- (-1.7574,0.3034) -- (0.7460,0.7148) -- cycle;
    \draw[gray!45,thin] (1.7574,-0.3034) -- (-0.7460,-0.7148) -- (-1.7574,0.3034) -- (0.7460,0.7148) -- cycle;
    \node[gray!70,font=\small] at (1.45,-0.55) {$L$};
    \draw[circ] (O) circle (1); 
    \draw[gray!60,thin,hidden] (1,0) arc[start angle=0,end angle=180,x radius=1,y radius=0.4067]; 
    \draw[gray!60,thin] (-1,0) arc[start angle=180,end angle=360,x radius=1,y radius=0.4067]; 
    \draw[gray!55,hidden] (O) -- (-0.9272,-0.1524);
    \draw[worstred,densely dashed] (Eone) -- (Wone);
    \draw[vec] (O) -- (Eone) node[lab,fill=gray!10,pos=1,above right=-1pt] {$\mathbf{v}_1$};
    \draw[vec] (O) -- (Etwo);
    \node[lab,fill=gray!10,anchor=west] at (1.03,0.12) {$\mathbf{s}$};
    \draw[vec] (O) -- (Wone);
    \node[lab,fill=gray!10,anchor=east] at (-1.04,0.17) {$\mathbf{w}_1$};
    \draw[vec,line width=1.1pt] (O) -- (Ethree);
    \node[lab,anchor=south] at (0,1.0) {$\mathbf{v}_2$};
    #2
    \node[farpt,inner sep=1.1pt] at (-0.3841,-0.0631) {}; 
    \node[pt,inner sep=0.8pt] at (O) {};
  \end{scope}}
\begin{tikzpicture}[scale=1.386,font=\small]
  \hookpanel{}{%
    \draw[vec,line width=1.1pt] (O) -- (mEthree);
    \node[lab,anchor=north] at (0,-1.0) {$\mathbf{w}_2$};
    \draw[worstred,densely dashed,line width=0.6pt] (Ethree) -- (mEthree);
    \node[lab,worstred,anchor=north] at (-0.47,-0.10) {$\mathbf{c}_1$};
    \node[lab,worstred,anchor=south east] at (-0.03,0.05) {$\mathbf{c}_2$};
    \node[panel] at (0,-1.55) {(a) the pair $\{\mathbf{v}_2,\mathbf{w}_2\}$ uncoupled};}
  \node[farpt,inner sep=1.1pt] at (0,0) {};
  \hookpanel{xshift=4.3cm}{%
    \draw[worstred,densely dashed] (Ethree) -- (-0.6556,-0.7537);
    \node[lab,worstred,anchor=east] at (-1.02,-0.47) {$\mathbf{c}_1=\mathbf{c}_2$};
    \draw[vec,line width=1.1pt] (O) -- (-0.6556,-0.7537);
    \node[lab,anchor=north east] at (-0.68,-0.80) {$\mathbf{w}_2$};
    \node[panel] at (0,-1.55) {(b) the pair $\{\mathbf{v}_2,\mathbf{w}_2\}$ coupled to $\mathbf{s}$};}
\end{tikzpicture}
\caption{The two positive bases of Example~\ref{ex:hook}. Both contain the triangle $\{\mathbf{s},\mathbf{v}_1,\mathbf{w}_1\}$ of the shaded plane $L$. The chords of the two pairs are dashed, in red. The red dots are their crossing points on the line of $\mathbf{s}$. In both sets, $\mathbf{c}_1=-(\sqrt2-1)\,\mathbf{s}$. (a) With $\mathbf{w}_2=-\mathbf{e}_3$, the chord of the pair $\{\mathbf{v}_2,\mathbf{w}_2\}$ passes through the origin, so $\mathbf{c}_2=\zero$. The pair is uncoupled. (b) With $\mathbf{w}_2=-(\mathbf{e}_3+\mathbf{e}_2)/\sqrt2$, it crosses the line of $\mathbf{s}$ at $\mathbf{c}_2=\mathbf{c}_1$. The pair is coupled to $\mathbf{s}$.}
\label{fig:hook}
\end{figure}

\begin{example}\label{ex:hook}
Let $D=\{\mathbf{s},\mathbf{v}_1,\mathbf{w}_1,\mathbf{v}_2,\mathbf{w}_2\}\subset\R^3$, with $\mathbf{s}=\mathbf{e}_2$, $\mathbf{v}_1=\mathbf{e}_1$, $\mathbf{w}_1=-(\mathbf{e}_1+\mathbf{e}_2)/\sqrt2$, $\mathbf{v}_2=\mathbf{e}_3$ and $\mathbf{w}_2=-(\mathbf{e}_3+\mathbf{e}_2)/\sqrt2$. Both chords cross the line of $\mathbf{s}$ at the same point $\mathbf{c}_1=\mathbf{c}_2=-(\sqrt2-1)\,\mathbf{s}$, so $D$ has the form of Theorem~\ref{thm:structure}. The pair $\{\mathbf{v}_2,\mathbf{w}_2\}$ is coupled to $\mathbf{s}$ (Figure~\ref{fig:hook}(b)). Replacing $\mathbf{w}_2$ by $-\mathbf{e}_3$ moves $\mathbf{c}_2$ to the origin and removes the coupling (Figure~\ref{fig:hook}(a)). A coupling is costly. Start with $\mathbf{B}=[\mathbf{s}]$, whose corner has squared norm $1$. Adding $\mathbf{w}_1$ adds $(1+1/\sqrt2)^2/(1/2)=3+2\sqrt2$, by Lemma~\ref{lem:add}. Adding $\mathbf{w}_2$ then adds $3+2\sqrt2$ again when the pair is coupled, but only $1$ when it is not. In both cases the corner reached is admissible. So the cosine measure is at most $1/\sqrt{7+4\sqrt2}\approx0.281$ with the coupling, and at most $1/\sqrt{5+2\sqrt2}\approx0.357$ without it. These two bounds are the exact values, as the algorithm of \cite{HJ20} confirms.
\end{example}

We now discuss the triangle alone  in its plane $L$. Write $\mathbf{d}_1=\mathbf{s}$, $\mathbf{d}_2=\mathbf{v}_1$ and $\mathbf{d}_3=\mathbf{w}_1$ for its three vectors. By Theorem~\ref{thm:structure} with $n=2$, they positively span $L$. Hence, the three vectors \emph{balance} \cite[Theorem~2.5]{Regis16}: there are positive weights $\lambda_1,\lambda_2,\lambda_3$, with sum $1$, such that
\begin{equation}\label{eq:balance}
\lambda_1\mathbf{d}_1+\lambda_2\mathbf{d}_2+\lambda_3\mathbf{d}_3=\zero .
\end{equation}
By \eqref{eq:plane} and \eqref{eq:balance}, any two of the three vectors span $L$. So the weights are unique, given that their sum is $1$. Moreover, the triangle has three corners, one for each choice of two of its vectors. Let $\mathbf{t}_j$ be the corner of the two vectors other than $\mathbf{d}_j$. The next example shows three facts about these corners. Lemma~\ref{lem:tri} then proves them for every triangle.

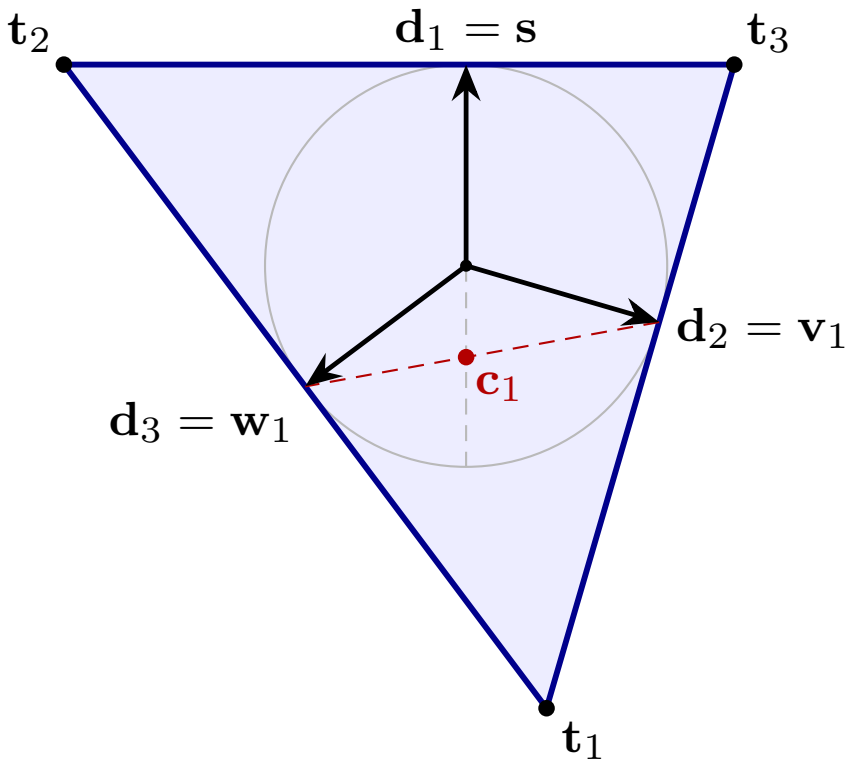
\begin{figure}[htbp]
\centering
\begin{tikzpicture}[scale=1.33,font=\small]
  \coordinate (O) at (0,0);
  \coordinate (S) at (0,1);
  \coordinate (V) at (0.96,-0.28);          
  \coordinate (W) at (-0.8,-0.6);           
  \coordinate (C) at (0,-0.454545);         
  \coordinate (Tone) at (0.4,-2.2);         
  \coordinate (Ttwo) at (-2,1);             
  \coordinate (Tthree) at (1.333333,1);     
  \fill[polarfill] (Tone) -- (Ttwo) -- (Tthree) -- cycle;
  \draw[circ] (O) circle (1);
  \draw[polarline] (Tone) -- (Ttwo) -- (Tthree) -- cycle;
  \draw[gray!55,hidden] (O) -- (0,-1);
  \draw[worstred,densely dashed] (V) -- (W);
  \draw[vec] (O) -- (S);
  \draw[vec] (O) -- (V);
  \draw[vec] (O) -- (W);
  \node[lab,anchor=south] at (0,1.03) {$\mathbf{d}_1=\mathbf{s}$};
  \node[lab,anchor=west] at (1.0,-0.31) {$\mathbf{d}_2=\mathbf{v}_1$};
  \node[lab,anchor=north east] at (-0.81,-0.63) {$\mathbf{d}_3=\mathbf{w}_1$};
  \node[farpt,inner sep=1.1pt] at (C) {};
  \node[lab,worstred,anchor=north west] at (0.0,-0.485) {$\mathbf{c}_1$};
  \node[pt] at (Tone) {}; \node[pt] at (Ttwo) {}; \node[pt] at (Tthree) {};
  \node[lab,anchor=north west] at (0.43,-2.22) {$\mathbf{t}_1$};
  \node[lab,anchor=south east] at (-2.01,1.02) {$\mathbf{t}_2$};
  \node[lab,anchor=south west] at (1.35,1.02) {$\mathbf{t}_3$};
  \node[pt,inner sep=0.8pt] at (O) {};
\end{tikzpicture}
\caption{The triangle of Example~\ref{ex:triangle}. Its three corners are the vertices of the blue triangle. Each corner $\mathbf{t}_j$ lies behind the vector $\mathbf{d}_j$ that it leaves out.}
\label{fig:triangle}
\end{figure}

\begin{example}\label{ex:triangle}
In $\R^2$, let $\mathbf{s}=[0,1]\T$, $\mathbf{v}_1=\bigl[\tfrac{24}{25},-\tfrac{7}{25}\bigr]\T$ and $\mathbf{w}_1=\bigl[-\tfrac45,-\tfrac35\bigr]\T$ (Figure~\ref{fig:triangle}). The chord from $\mathbf{v}_1$ to $\mathbf{w}_1$ crosses the line of $\mathbf{s}$ at $\mathbf{c}_1=-\tfrac{5}{11}\,\mathbf{s}$. So $D=\{\mathbf{s},\mathbf{v}_1,\mathbf{w}_1\}$ has the form of Theorem~\ref{thm:structure} with $n=2$, and it is its own triangle. Its weights are $\lambda_1=\lambda_2=\tfrac{5}{16}$ and $\lambda_3=\tfrac38$. By \eqref{eq:two}, its corners are $\mathbf{t}_1=\bigl[\tfrac25,-\tfrac{11}{5}\bigr]\T$, $\mathbf{t}_2=[-2,1]\T$ and $\mathbf{t}_3=\bigl[\tfrac43,1\bigr]\T$. Each corner lies behind the vector that it leaves out: $\mathbf{t}_1\T\mathbf{d}_1=\mathbf{t}_2\T\mathbf{d}_2=-\tfrac{11}{5}$ and $\mathbf{t}_3\T\mathbf{d}_3=-\tfrac53$. Note that  the corners balance with the same weights: $\tfrac{5}{16}\mathbf{t}_1+\tfrac{5}{16}\mathbf{t}_2+\tfrac38\mathbf{t}_3=\zero$. The squared norms of the corners are $5$, $5$ and $\tfrac{25}{9}$. It follows that their weighted average is
\[
\frac{5}{16}\cdot5+\frac{5}{16}\cdot5+\frac38\cdot\frac{25}{9}=\frac{25}{6}\ \ge\ 4 .
\]
\end{example}

\vspace{0.2cm}
\begin{lemma}[the triangle]\label{lem:tri}
Let $\mathbf{d}_1,\mathbf{d}_2,\mathbf{d}_3$ be the vectors of the triangle, $L$ its plane, $\lambda_1,\lambda_2,\lambda_3$ their weights in \eqref{eq:balance}, and $\mathbf{t}_1,\mathbf{t}_2,\mathbf{t}_3$ its corners. Then the following holds:
\begin{enumerate}[label=(\roman*)]
\item Each corner lies behind the vector that it leaves out. That is, $\mathbf{t}_j\T\mathbf{d}_j=-(1-\lambda_j)/\lambda_j<0$.
\item The corners balance with the same weights. That is, $\lambda_1\mathbf{t}_1+\lambda_2\mathbf{t}_2+\lambda_3\mathbf{t}_3=\zero$.
\item The weighted average of their squared norms is at least $4$. That is,
\begin{equation}\label{eq:four}
\lambda_1\norm{\mathbf{t}_1}^2+\lambda_2\norm{\mathbf{t}_2}^2+\lambda_3\norm{\mathbf{t}_3}^2\ \ge\ 4 .
\end{equation}
Equality holds if and only if the triangle is a regular simplex of $L$.
\end{enumerate}
\end{lemma}

\begin{proof}
We first prove (i). Take the inner product of \eqref{eq:balance} with $\mathbf{t}_j$. Since $\mathbf{t}_j\T\mathbf{d}_i=1$ for $i\ne j$, we get $\lambda_j\,\mathbf{t}_j\T\mathbf{d}_j+(1-\lambda_j)=0$.

Next, we prove (ii). Since $\mathbf{t}_1,\mathbf{t}_2,\mathbf{t}_3$ lie in $L$, the vector $\mathbf{y}=\lambda_1\mathbf{t}_1+\lambda_2\mathbf{t}_2+\lambda_3\mathbf{t}_3$  also lies in $L$. For each $i$, we have $\mathbf{y}\T\mathbf{d}_i=\lambda_i\,\mathbf{t}_i\T\mathbf{d}_i+(1-\lambda_i)=0$ by (i). Since $\mathbf{d}_1$ and $\mathbf{d}_2$ span $L$, we get $\mathbf{y}=\zero$.

Finally, we prove (iii). Let $a_j=(1-\lambda_j)/\lambda_j$. A vector is at least as long as its component along a unit vector. So $\norm{\mathbf{t}_j}\ge|\mathbf{t}_j\T\mathbf{d}_j|=a_j$ by (i). The numbers $a_j$ have weighted average $\lambda_1a_1+\lambda_2a_2+\lambda_3a_3=(1-\lambda_1)+(1-\lambda_2)+(1-\lambda_3)=2$. So
\begin{align*}
\sum_{j=1}^3\lambda_j\norm{\mathbf{t}_j}^2\ &\ge\ \sum_{j=1}^3\lambda_j\,a_j^2\\
&=\ \sum_{j=1}^3\lambda_j\,(a_j-2)^2+4\sum_{j=1}^3\lambda_j\,a_j-4\sum_{j=1}^3\lambda_j\\
&=\ \sum_{j=1}^3\lambda_j\,(a_j-2)^2+8-4\\
&\ge\ 4 .
\end{align*}

Now suppose that equality holds. Then $a_j=2$ for every $j$, so the three weights are equal to $\frac13$. Also, $\norm{\mathbf{t}_j}=|\mathbf{t}_j\T\mathbf{d}_j|$.  Hence, $\mathbf{t}_j$ is a multiple of $\mathbf{d}_j$, and $\mathbf{t}_j=-2\,\mathbf{d}_j$. For $i\ne j$, we get $1=\mathbf{t}_j\T\mathbf{d}_i=-2\,\mathbf{d}_j\T\mathbf{d}_i$. So the three inner products are $-\frac12$. This means that the triangle is a regular simplex of $L$. Conversely, the vectors of a regular simplex of $L$ add up to zero, so their weights are $\frac13$, and by \eqref{eq:two} their corners have squared norm $2/(1-\frac12)=4$.
\end{proof}

By Lemma~\ref{lem:tri}, the squared norms of the corners of the triangle have weighted average at least $4$. We now add the pairs $2,\dots,n-1$. The process is the following. From each corner $\mathbf{t}_j$ of the triangle, we build a basis of $\R^n$ contained in $D$ whose corner is admissible for $D$.
\vspace{0.2cm}
\begin{lemma}[three far corners]\label{lem:three}
Let $D$ be as in Theorem~\ref{thm:structure}, with $\mathbf{c}_1$ the crossing point farthest from the origin. For each corner $\mathbf{t}_j$ of the triangle, the set $D$ contains a basis of $\R^n$ whose corner $\mathbf{x}_j$ is admissible for $D$ and satisfies
\begin{equation}\label{eq:three}
\norm{\mathbf{x}_j}^2\ \ge\ \norm{\mathbf{t}_j}^2+\sum_{k=2}^{n-1}\big(1-\mathbf{c}_k\T\mathbf{t}_j\big)^2 ,\qquad j\in\{1,2,3\}.
\end{equation}
\end{lemma}

\begin{proof}
Fix $j$. Start with the matrix $\mathbf{B}$ whose columns are the two vectors of the triangle other than $\mathbf{d}_j$. Its corner is $\mathbf{t}_j$, and $\spn(\mathbf{B})=L$. Take the pairs $k=2,\dots,n-1$ one after the other, and add to $\mathbf{B}$ the better of $\mathbf{v}_k$ and $\mathbf{w}_k$ (the one that pushes the corner farther). At iteration $k$, $\spn(\mathbf{B})$ contains $L$, hence it contains $\mathbf{c}_k$. By \eqref{eq:plane}, it is equal to $\spn\{\mathbf{s},\mathbf{v}_1,\dots,\mathbf{v}_{k-1}\}$. So it does not contain $\mathbf{v}_k$. Therefore,  Lemma~\ref{lem:pair} can be applied. By Lemma~\ref{lem:add}, each step so far has moved the corner orthogonally to $L$, and $\mathbf{c}_k$ lies in $L$. So the gap of $\mathbf{c}_k$ is still $1-\mathbf{c}_k\T\mathbf{t}_j$, and the better vector adds at least the square of this gap. When the process terminates, $\mathbf{B}$ is a basis of $\R^n$ contained in $D$, and its corner $\mathbf{x}_j$ satisfies \eqref{eq:three}.

Now we show that the corner $\mathbf{x}_j$ is admissible, i.e., $\mathbf{x}_j\T\mathbf{d}\le1$ for every $\mathbf{d}\in D$. Recall that $\mathbf{x}_j\T\mathbf{b}=1$ for every column $\mathbf{b}$ of $\mathbf{B}$. Write $\mathbf{c}_k=-\kappa_k\,\mathbf{s}$. Then $\kappa_1>0$, because $\mathbf{c}_1\ne\zero$. Also, $0\le\kappa_k\le\kappa_1$ for every $k$, because $\mathbf{c}_k$ lies on the segment from the origin to $\mathbf{c}_1$. We first show that $\mathbf{x}_j\T\mathbf{s}\le1$ and that $\mathbf{x}_j\T\mathbf{c}_k\le1$ for every $k$. If $\mathbf{s}$ is a column of $\mathbf{B}$, then $\mathbf{x}_j\T\mathbf{s}=1$ and $\mathbf{x}_j\T\mathbf{c}_k=-\kappa_k\le0$. Otherwise, $\mathbf{v}_1$ and $\mathbf{w}_1$ are columns of $\mathbf{B}$. The point $\mathbf{c}_1$ is a weighted average of them, so $\mathbf{x}_j\T\mathbf{c}_1=1$. Hence $\mathbf{x}_j\T\mathbf{s}=-1/\kappa_1<0$ and $\mathbf{x}_j\T\mathbf{c}_k=\kappa_k/\kappa_1\le1$.

Now take a vector of a pair that is not a column of $\mathbf{B}$. Suppose that it is $\mathbf{w}_k$ (the case of $\mathbf{v}_k$ follows the same argument). Then $\mathbf{v}_k$ is a column of $\mathbf{B}$, by construction. The point $\mathbf{c}_k$ is a weighted average $\theta\,\mathbf{v}_k+(1-\theta)\,\mathbf{w}_k$ with $0<\theta<1$. So $\mathbf{x}_j\T\mathbf{c}_k=\theta+(1-\theta)\,\mathbf{x}_j\T\mathbf{w}_k$. Since $\mathbf{x}_j\T\mathbf{c}_k\le1$, we get $\mathbf{x}_j\T\mathbf{w}_k\le1$. So $\mathbf{x}_j$ is admissible for $D$.
\end{proof}

\FloatBarrier

\vspace{0.2cm}
\begin{theorem}[optimal positive bases of size $2n-1$]\label{thm:main}
Let $n\ge2$. Let $D$ be a positive basis of $\R^n$ consisting of $2n-1$ unit vectors. Then
\[
\cm(D)\ \le\ \frac{1}{\sqrt{n+2}}.
\]
Equality holds if and only if $D$ consists of a regular simplex of a plane $L$ and of $n-2$ pairs $\{\pm\mathbf{q}_2\},\dots,\{\pm\mathbf{q}_{n-1}\}$, where $\{\mathbf{q}_2,\dots,\mathbf{q}_{n-1}\}$ is an orthonormal basis of $L^\perp$.
\end{theorem}

\begin{proof}
Write $D$ as in Theorem~\ref{thm:structure}, with $\mathbf{c}_1$ the crossing point farthest from the origin. Let $\mathbf{x}_1,\mathbf{x}_2,\mathbf{x}_3$ be the corners of Lemma~\ref{lem:three}, and let $M$ be the largest of their squared norms. By Lemma~\ref{lem:far}, $\cm(D)\le1/\sqrt{M}$. Therefore, it suffices to show that $M\ge n+2$. Again, we use the fact that the largest of three numbers is at least any weighted average of them. We use the weights of the triangle. For $j\in\{1,2,3\}$ and $k\in\{2,\dots,n-1\}$, denote the gap of $\mathbf{c}_k$ at the corner $\mathbf{t}_j$ by $g_{jk}=1-\mathbf{c}_k\T\mathbf{t}_j$. Then \eqref{eq:three} gives
\begin{align}
M\ &=\ \sum_{j=1}^{3}\lambda_j\,M\notag\\*
&\ge\ \sum_{j=1}^{3}\lambda_j\norm{\mathbf{x}_j}^2\notag\\*
&\ge\ \sum_{j=1}^{3}\lambda_j\Big(\norm{\mathbf{t}_j}^2+\sum_{k=2}^{n-1}g_{jk}^2\Big)\notag\\*
&=\ \sum_{j=1}^{3}\lambda_j\norm{\mathbf{t}_j}^2+\sum_{k=2}^{n-1}\,\sum_{j=1}^{3}\lambda_j\,g_{jk}^2 .\label{eq:mean}
\end{align}

By Lemma~\ref{lem:tri}(iii), the first sum is at least $4$.

Next, each pair gives at least $1$. To see this, fix $k\ge2$. By Lemma~\ref{lem:tri}(ii), the three gaps $g_{1k},g_{2k},g_{3k}$ have weighted average $1-\mathbf{c}_k\T(\lambda_1\mathbf{t}_1+\lambda_2\mathbf{t}_2+\lambda_3\mathbf{t}_3)=1$. Recall  that the average of the squares is at least the square of the average. Hence
\begin{align}
\sum_{j=1}^{3}\lambda_j\,(g_{jk})^2\ &=\ \sum_{j=1}^{3}\lambda_j\,(g_{jk}-1)^2+2\sum_{j=1}^{3}\lambda_j\,g_{jk}-\sum_{j=1}^{3}\lambda_j\notag\\*
&=\ \sum_{j=1}^{3}\lambda_j\,(g_{jk}-1)^2+2-1\ \ge\ 1 .\label{eq:var}
\end{align}
Hence $M\ge4+\sum_{k=2}^{n-1}1=4+(n-2)=n+2$.

Now suppose that equality holds. That is, $\cm(D)=1/\sqrt{n+2}$. Then $M\le n+2$ by Lemma~\ref{lem:far}. So every inequality above is an equality. Since the weights are positive, \eqref{eq:three} is an equality for every $j$. First, equality in \eqref{eq:four} says that the triangle is a regular simplex of $L$. Next, equality in \eqref{eq:var} gives $g_{jk}=1$. This means  $\mathbf{c}_k\T\mathbf{t}_j=0$ for every $j$. The point $\mathbf{c}_k$ is a multiple of $\mathbf{s}$, and $\mathbf{t}_2\T\mathbf{s}=1$. So $\mathbf{c}_k$ must be equal to $\zero$ and we get $\mathbf{w}_k=-\mathbf{v}_k$ for $k\ge2$. Finally, fix $j$ and follow the construction of Lemma~\ref{lem:three}. Equality in \eqref{eq:three} means that each pair added exactly the square of its gap, which is $1$. By the equality case of Lemma~\ref{lem:pair}, $\mathbf{v}_k$ or $-\mathbf{v}_k$ is orthogonal to $\spn(\mathbf{B})$ at iteration $k$. This subspace contains $L$ and $\mathbf{v}_2,\dots,\mathbf{v}_{k-1}$. So $\mathbf{v}_2,\dots,\mathbf{v}_{n-1}$ are orthogonal to each other and to $L$. Thus $D$ has the stated form, with $\mathbf{q}_k=\mathbf{v}_k$.

Conversely, a set of the stated form consists of regular simplices in mutually orthogonal subspaces of dimensions $2,1,\dots,1$. These are the regular simplex of $L$ and the $n-2$ pairs. The cosine measure of this set is $(2^2+1^2+\dots+1^2)^{-1/2}=1/\sqrt{n+2}$ \cite[Theorem~33 and Corollary~34]{HJP23}.
\end{proof}

For $n=2$, $D$ is a minimal positive basis of the plane, and the bound $\cm(D)\le\frac12$ of Theorem~\ref{thm:main} is the planar case of \cite[Theorem~1]{Naevdal19}.

\begin{figure}[htbp]
\centering
\begin{tikzpicture}[scale=2.4,font=\small]
  \coordinate (O) at (0,0);
  \coordinate (tz) at (-0.3746,-0.3771); 
  \coordinate (to) at (0.9903,0.0566); 
  \coordinate (tt) at (-0.6157,0.3205); 
  \coordinate (up) at (0,0.9135); 
  \coordinate (dn) at (0,-0.9135); 
  \draw[circ] (O) circle (1);
  \draw[gray!60,thin,hidden] (1,0) arc[start angle=0,end angle=180,x radius=1,y radius=0.4067];
  \draw[gray!60,thin] (-1,0) arc[start angle=180,end angle=360,x radius=1,y radius=0.4067];
  \fill[polarfill] (tz) -- (to) -- (up) -- cycle;
  \fill[polarfill] (tt) -- (tz) -- (up) -- cycle;
  \fill[blue!12] (tz) -- (to) -- (dn) -- cycle;
  \draw[worstred,densely dashed] (to) -- (tt);
  \draw[gray!55,hidden] (O) -- (0.3746,0.3771);
  \draw[polarblue,thin,hidden] (tt) -- (dn);
  \draw[polarblue,thin] (tz) -- (to) -- (up) -- (tz) -- (dn) -- (to);
  \draw[polarblue,thin] (tt) -- (tz);
  \draw[polarblue,thin] (tt) -- (up);
  \draw[vec,thin] (O) -- (tz) node[lab,fill=white,pos=1,below left=-1pt] {$\mathbf{s}$};
  \draw[vec,thin] (O) -- (to);
  \node[lab,anchor=west] at (1.03,0.06) {$\mathbf{v}_1$};
  \draw[vec,thin] (O) -- (tt) node[lab,fill=white,pos=1,above left=-1pt] {$\mathbf{w}_1$};
  \draw[vec,thin] (O) -- (up);
  \node[lab,anchor=south] at (0,1.01) {$\mathbf{v}_2$};
  \draw[vec,thin] (O) -- (dn);
  \node[lab,anchor=north] at (0,-1.01) {$\mathbf{w}_2$};
  \node[farpt,inner sep=1.1pt] at (0.1873,0.1886) {};
  \node[lab,worstred,anchor=north west] at (0.205,0.165) {$\mathbf{c}_1$};
  \node[pt] at (tz) {}; \node[pt] at (to) {}; \node[pt] at (tt) {}; \node[pt] at (up) {}; \node[pt] at (dn) {};
  \node[pt,inner sep=0.8pt] at (O) {};
\end{tikzpicture}
\caption{The positive basis $\mathbb{D}_{3,5}$. Its five vectors are labelled $\mathbf{s},\mathbf{v}_1,\mathbf{w}_1,\mathbf{v}_2,\mathbf{w}_2$ in the order in which the text lists them. The chord from $\mathbf{v}_1$ to $\mathbf{w}_1$ (dashed, in red) crosses the line of $\mathbf{s}$ at $\mathbf{c}_1=-\frac12\mathbf{s}$ (red dot). The pair $\{\mathbf{v}_2,\mathbf{w}_2\}$ is uncoupled. This is the case of equality of Theorem~\ref{thm:main} for $n=3$, with cosine measure $1/\sqrt5\approx0.447$.}
\label{fig:bipyramid}
\end{figure}
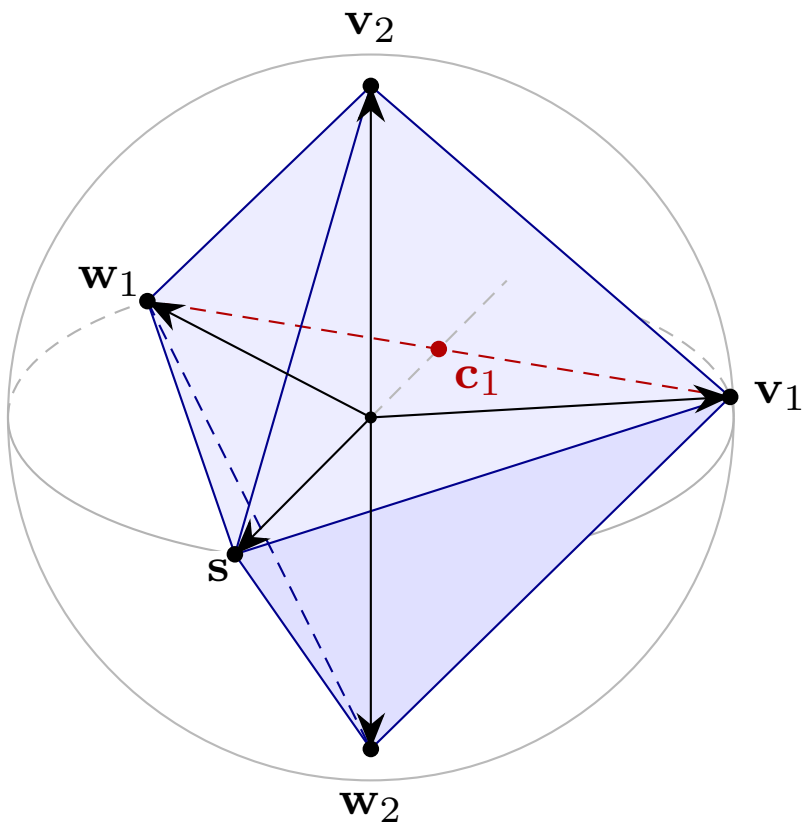

The extremal set is the optimal orthogonally structured positive basis of size $2n-1$ of \cite[Definition~32 and Theorem~33]{HJP23}. It is unique up to an isometry of $\R^n$. So Theorem~\ref{thm:main} settles Conjecture~\ref{conj:main} for the size $2n-1$. For $n=3$, the extremal set is the set $\mathbb{D}_{3,5}$ of \cite[Theorem~31]{HJP23}: a regular simplex of the horizontal plane and the two vertical directions,
\[
\mathbb{D}_{3,5}=\Big\{\,[1,0,0]\T,\ \bigl[-\tfrac12,\tfrac{\sqrt3}2,0\bigr]\T,\ \bigl[-\tfrac12,-\tfrac{\sqrt3}2,0\bigr]\T,\ [0,0,1]\T,\ [0,0,-1]\T\,\Big\}.
\]
Its five points on the unit sphere are the vertices of a triangular bipyramid (Figure~\ref{fig:bipyramid}). 

\FloatBarrier
\backmatter

\bmhead{Acknowledgements}
The author thanks Manish Krishan Lal for helping clarify the distinction between optimality among orthogonally structured positive bases and optimality among all positive bases of a given size. Lal also drew the author's attention to the spherical-covering results of Sch\"utte and of B\"or\"oczky and Wintsche, in particular to the fact that Sch\"utte's theorem already settles the case of five vectors in $\R^3$.

\section*{Declarations}
\bmhead{Funding}
This work was supported by the American University of Sharjah, Faculty Research Grant FRG26-S27.

\bmhead{Use of generative AI}
The author used Claude (Opus~5.5 and Fable~5.2) between October 3, 2026 and December 12, 2026 for the following tasks: exploring or checking parts of the proofs, numerical checks, literature search. Also, it has been used to develop and refine the arguments of Section~\ref{sec:main} that build a basis one vector at a time (Lemmas~\ref{lem:add}, \ref{lem:pair}, \ref{lem:tri} and~\ref{lem:three}, and the proof of Theorem~\ref{thm:main}). Furthermore, it has been used for rewording and restructuring the text, and editing the TikZ code of the figures. The author verified all AI-assisted content, including every proof and every citation, and takes full responsibility for the content of this work.

\bmhead{Conflict of interest}
The author declares no competing interests.

\bmhead{Data availability}
No datasets were generated or analyzed in this work. 

\bibliography{main-2n-1}


\begin{thebibliography}{17}
\ifx \bisbn   \undefined \def \bisbn  #1{ISBN #1}\fi
\ifx \binits  \undefined \def \binits#1{#1}\fi
\ifx \bauthor  \undefined \def \bauthor#1{#1}\fi
\ifx \batitle  \undefined \def \batitle#1{#1}\fi
\ifx \bjtitle  \undefined \def \bjtitle#1{#1}\fi
\ifx \bvolume  \undefined \def \bvolume#1{\textbf{#1}}\fi
\ifx \byear  \undefined \def \byear#1{#1}\fi
\ifx \bissue  \undefined \def \bissue#1{#1}\fi
\ifx \bfpage  \undefined \def \bfpage#1{#1}\fi
\ifx \blpage  \undefined \def \blpage #1{#1}\fi
\ifx \burl  \undefined \def \burl#1{\textsf{#1}}\fi
\ifx \doiurl  \undefined \def \doiurl#1{\url{https://doi.org/#1}}\fi
\ifx \betal  \undefined \def \betal{\textit{et al.}}\fi
\ifx \binstitute  \undefined \def \binstitute#1{#1}\fi
\ifx \binstitutionaled  \undefined \def \binstitutionaled#1{#1}\fi
\ifx \bctitle  \undefined \def \bctitle#1{#1}\fi
\ifx \beditor  \undefined \def \beditor#1{#1}\fi
\ifx \bpublisher  \undefined \def \bpublisher#1{#1}\fi
\ifx \bbtitle  \undefined \def \bbtitle#1{#1}\fi
\ifx \bedition  \undefined \def \bedition#1{#1}\fi
\ifx \bseriesno  \undefined \def \bseriesno#1{#1}\fi
\ifx \blocation  \undefined \def \blocation#1{#1}\fi
\ifx \bsertitle  \undefined \def \bsertitle#1{#1}\fi
\ifx \bsnm \undefined \def \bsnm#1{#1}\fi
\ifx \bsuffix \undefined \def \bsuffix#1{#1}\fi
\ifx \bparticle \undefined \def \bparticle#1{#1}\fi
\ifx \barticle \undefined \def \barticle#1{#1}\fi
\bibcommenthead
\ifx \bconfdate \undefined \def \bconfdate #1{#1}\fi
\ifx \botherref \undefined \def \botherref #1{#1}\fi
\ifx \url \undefined \def \url#1{\textsf{#1}}\fi
\ifx \bchapter \undefined \def \bchapter#1{#1}\fi
\ifx \bbook \undefined \def \bbook#1{#1}\fi
\ifx \bcomment \undefined \def \bcomment#1{#1}\fi
\ifx \oauthor \undefined \def \oauthor#1{#1}\fi
\ifx \citeauthoryear \undefined \def \citeauthoryear#1{#1}\fi
\ifx \endbibitem  \undefined \def \endbibitem {}\fi
\ifx \bconflocation  \undefined \def \bconflocation#1{#1}\fi
\ifx \arxivurl  \undefined \def \arxivurl#1{\textsf{#1}}\fi
\csname PreBibitemsHook\endcsname

\bibitem[\protect\citeauthoryear{Audet and Hare}{2017}]{AudetHare17}
\begin{bbook}
\bauthor{\bsnm{Audet}, \binits{C.}},
\bauthor{\bsnm{Hare}, \binits{W.}}:
\bbtitle{Derivative-Free and Blackbox Optimization}.
\bsertitle{Springer Series in Operations Research and Financial Engineering}.
\bpublisher{Springer},
\blocation{Cham}
(\byear{2017})
\end{bbook}
\endbibitem

\bibitem[\protect\citeauthoryear{Davis}{1954}]{Davis54}
\begin{barticle}
\bauthor{\bsnm{Davis}, \binits{C.}}:
\batitle{Theory of positive linear dependence}.
\bjtitle{American Journal of Mathematics}
\bvolume{76},
\bfpage{733}--\blpage{746}
(\byear{1954})
\end{barticle}
\endbibitem

\bibitem[\protect\citeauthoryear{Kolda et~al.}{2003}]{KLT03}
\begin{barticle}
\bauthor{\bsnm{Kolda}, \binits{T.}},
\bauthor{\bsnm{Lewis}, \binits{R.}},
\bauthor{\bsnm{Torczon}, \binits{V.}}:
\batitle{Optimization by direct search: new perspectives on some classical and modern methods}.
\bjtitle{SIAM Review}
\bvolume{45},
\bfpage{385}--\blpage{482}
(\byear{2003})
\end{barticle}
\endbibitem

\bibitem[\protect\citeauthoryear{Dodangeh et~al.}{2016}]{DVZ16}
\begin{barticle}
\bauthor{\bsnm{Dodangeh}, \binits{M.}},
\bauthor{\bsnm{Vicente}, \binits{L.}},
\bauthor{\bsnm{Zhang}, \binits{Z.}}:
\batitle{On the optimal order of worst case complexity of direct search}.
\bjtitle{Optimization Letters}
\bvolume{10},
\bfpage{699}--\blpage{708}
(\byear{2016})
\end{barticle}
\endbibitem

\bibitem[\protect\citeauthoryear{Hare and Jarry-Bolduc}{2020}]{HJ20}
\begin{barticle}
\bauthor{\bsnm{Hare}, \binits{W.}},
\bauthor{\bsnm{Jarry-Bolduc}, \binits{G.}}:
\batitle{A deterministic algorithm to compute the cosine measure of a finite positive spanning set}.
\bjtitle{Optimization Letters}
\bvolume{14},
\bfpage{1305}--\blpage{1316}
(\byear{2020})
\end{barticle}
\endbibitem

\bibitem[\protect\citeauthoryear{Audet et~al.}{2025}]{AHJ25}
\begin{barticle}
\bauthor{\bsnm{Audet}, \binits{C.}},
\bauthor{\bsnm{Hare}, \binits{W.}},
\bauthor{\bsnm{Jarry-Bolduc}, \binits{G.}}:
\batitle{The cosine measure relative to a subspace}.
\bjtitle{Computational Optimization and Applications}
\bvolume{92},
\bfpage{125}--\blpage{153}
(\byear{2025})
\end{barticle}
\endbibitem

\bibitem[\protect\citeauthoryear{N{\ae}vdal}{2019}]{Naevdal19}
\begin{barticle}
\bauthor{\bsnm{N{\ae}vdal}, \binits{G.}}:
\batitle{Positive bases with maximal cosine measure}.
\bjtitle{Optimization Letters}
\bvolume{13},
\bfpage{1381}--\blpage{1388}
(\byear{2019})
\end{barticle}
\endbibitem

\bibitem[\protect\citeauthoryear{Hare et~al.}{2023}]{HJP23}
\begin{barticle}
\bauthor{\bsnm{Hare}, \binits{W.}},
\bauthor{\bsnm{Jarry-Bolduc}, \binits{G.}},
\bauthor{\bsnm{Planiden}, \binits{C.}}:
\batitle{Nicely structured positive bases with maximal cosine measure}.
\bjtitle{Optimization Letters}
\bvolume{17},
\bfpage{1495}--\blpage{1515}
(\byear{2023})
\end{barticle}
\endbibitem

\bibitem[\protect\citeauthoryear{Sch{\"u}tte}{1955}]{Schutte55}
\begin{barticle}
\bauthor{\bsnm{Sch{\"u}tte}, \binits{K.}}:
\batitle{{\"U}berdeckungen der {K}ugel mit h{\"o}chstens acht {K}reisen}.
\bjtitle{Mathematische Annalen}
\bvolume{129},
\bfpage{181}--\blpage{186}
(\byear{1955})
\end{barticle}
\endbibitem

\bibitem[\protect\citeauthoryear{B{\"o}r{\"o}czky and Wintsche}{2003}]{BoroczkyWintsche03}
\begin{bchapter}
\bauthor{\bsnm{B{\"o}r{\"o}czky}, \binits{K.} \bsuffix{Jr.}},
\bauthor{\bsnm{Wintsche}, \binits{G.}}:
\bctitle{Covering the sphere by equal spherical balls}.
In: \beditor{\bsnm{Aronov}, \binits{B.}},
\beditor{\bsnm{Basu}, \binits{S.}},
\beditor{\bsnm{Pach}, \binits{J.}},
\beditor{\bsnm{Sharir}, \binits{M.}} (eds.)
\bbtitle{Discrete and Computational Geometry: The Goodman--Pollack Festschrift}.
\bsertitle{Algorithms and Combinatorics},
vol. \bseriesno{25},
pp. \bfpage{235}--\blpage{251}.
\bpublisher{Springer},
\blocation{Berlin}
(\byear{2003})
\end{bchapter}
\endbibitem

\bibitem[\protect\citeauthoryear{Cornaz et~al.}{2025}]{CKR25}
\begin{barticle}
\bauthor{\bsnm{Cornaz}, \binits{D.}},
\bauthor{\bsnm{Kerleau}, \binits{S.}},
\bauthor{\bsnm{Royer}, \binits{C.W.}}:
\batitle{A characterization of positive spanning sets with ties to strongly edge-connected digraphs}.
\bjtitle{Discrete Applied Mathematics}
\bvolume{374},
\bfpage{105}--\blpage{119}
(\byear{2025})
\end{barticle}
\endbibitem

\bibitem[\protect\citeauthoryear{Kerleau}{2025}]{Kerleau25}
\begin{botherref}
\oauthor{\bsnm{Kerleau}, \binits{S.}}:
Graphical and geometrical perspectives on positive spanning sets with applications to derivative-free optimization.
PhD thesis,
Universit{\'e} Paris Sciences et Lettres
(2025).
HAL: tel-05449035
\end{botherref}
\endbibitem

\bibitem[\protect\citeauthoryear{Jarry-Bolduc et~al.}{2020}]{JNS20}
\begin{barticle}
\bauthor{\bsnm{Jarry-Bolduc}, \binits{G.}},
\bauthor{\bsnm{Nadeau}, \binits{P.}},
\bauthor{\bsnm{Singh}, \binits{S.}}:
\batitle{Uniform simplex of an arbitrary orientation}.
\bjtitle{Optimization Letters}
\bvolume{14},
\bfpage{1407}--\blpage{1417}
(\byear{2020})
\end{barticle}
\endbibitem

\bibitem[\protect\citeauthoryear{Hare and Sun}{2026}]{HareSun25}
\begin{barticle}
\bauthor{\bsnm{Hare}, \binits{W.}},
\bauthor{\bsnm{Sun}, \binits{S.}}:
\batitle{On the computation of cosine measures in high dimensions}.
\bjtitle{EURO Journal on Computational Optimization}
\bvolume{14},
\bfpage{100143}
(\byear{2026})
\end{barticle}
\endbibitem

\bibitem[\protect\citeauthoryear{Hare et~al.}{2024}]{HJKR24}
\begin{barticle}
\bauthor{\bsnm{Hare}, \binits{W.}},
\bauthor{\bsnm{Jarry-Bolduc}, \binits{G.}},
\bauthor{\bsnm{Kerleau}, \binits{S.}},
\bauthor{\bsnm{Royer}, \binits{C.W.}}:
\batitle{Using orthogonally structured positive bases for constructing positive $k$-spanning sets with cosine measure guarantees}.
\bjtitle{Linear Algebra and its Applications}
\bvolume{680},
\bfpage{183}--\blpage{207}
(\byear{2024})
\end{barticle}
\endbibitem

\bibitem[\protect\citeauthoryear{Romanowicz}{1987}]{Romanowicz87}
\begin{barticle}
\bauthor{\bsnm{Romanowicz}, \binits{Z.}}:
\batitle{Geometric structure of positive bases in linear spaces}.
\bjtitle{Applicationes Mathematicae}
\bvolume{19},
\bfpage{557}--\blpage{567}
(\byear{1987})
\end{barticle}
\endbibitem

\bibitem[\protect\citeauthoryear{Regis}{2016}]{Regis16}
\begin{barticle}
\bauthor{\bsnm{Regis}, \binits{R.}}:
\batitle{On the properties of positive spanning sets and positive bases}.
\bjtitle{Optimization and Engineering}
\bvolume{17},
\bfpage{229}--\blpage{262}
(\byear{2016})
\end{barticle}
\endbibitem

\end{thebibliography}

\end{document}